\documentclass[11pt,a4paper]{article}
\usepackage[T1]{fontenc}
\usepackage[utf8]{inputenc}
\usepackage[english]{babel}
\usepackage{amsmath,amssymb,amsthm,stmaryrd}
\usepackage{microtype}
\usepackage[hidelinks]{hyperref}
\usepackage[margin=1in]{geometry}
\usepackage{lmodern}
\numberwithin{equation}{section}
\newtheorem{theorem}{Theorem}[section]
\newtheorem{proposition}[theorem]{Proposition}
\newtheorem{lemma}[theorem]{Lemma}
\newtheorem{corollary}[theorem]{Corollary}
\newtheorem{definition}[theorem]{Definition}
\title{Symbolic and Ordered Dynamics of a Substitution Subshift Related to the Grigorchuk Group}
\author{An\i l \"{O}zdemir\\Department of Mathematics, TED University, Ankara, T\"urkiye\\\texttt{anil.ozdemir@tedu.edu.tr}\\\href{https://orcid.org/0000-0001-5447-9780}{ORCID: 0000-0001-5447-9780}}
\date{}
\begin{document}
	\maketitle
	\begin{abstract}
		We study the minimal substitution subshift defined by
		\[
		a\mapsto aca,\qquad b\mapsto d,\qquad c\mapsto b,\qquad d\mapsto c,
		\]
		which is related to the first Grigorchuk group. We compute return words for a nested family of cylinders and show how they decompose from one level to the next. The decompositions lead to stationary Kakutani--Rokhlin refinement data and a properly ordered Bratteli--Vershik model. From this model, we compute the ordered dimension group
		\[
		K_0(\Omega,S)\cong\mathbb Z[1/8]\oplus\mathbb Z\oplus\mathbb Z,
		\]
		including its positive cone and order unit.
		
		We also compute the exact cylinder-separation constant $N_4(\Omega)=12$. Using known results on topological full groups, we obtain generators for the commutator subgroup. They are local three-cycles defined by words of length $14$. We then compute the abelianization
		\[
		[[S]]/[[S]]'\cong\mathbb Z\oplus(\mathbb Z/2\mathbb Z)^2
		\]
		and give explicit generators for the index kernel and the full group. Finally, we use the first return map on a cylinder to construct a lamplighter subgroup inside the commutator subgroup. All calculations use the original symbolic coordinates.
	\end{abstract}
	
	
	\section{Introduction}
	\label{sec:introduction}
	
	Substitution subshifts allow us to study orbit structure using finite words; see Queff\'elec~\cite{Queffelec2010} for background. Return words and Kakutani--Rokhlin partitions connect this symbolic approach to Bratteli--Vershik models and ordered dimension groups. Herman, Putnam and Skau~\cite{HermanPutnamSkau1992} developed the ordered Bratteli approach to Cantor minimal systems. Durand, Host and Skau~\cite{DurandHostSkau1999} studied stationary Bratteli diagrams and dimension groups for substitution minimal systems. See also Putnam~\cite{Put18}.
	
	The topological full group gives another way to study the orbits. For a homeomorphism $T$ of a Cantor space $X$, its elements move each point along its $T$-orbit by a locally constant integer amount. Giordano, Putnam and Skau~\cite{GPS99} studied the connection with orbit equivalence and ordered invariants. For minimal subshifts, we can describe these maps using finite words and cylinder sets.
	
	Matui established simplicity and finite-generation results for commutator subgroups of topological full groups of minimal subshifts and described their abelian quotients~\cite{Mat06}. Grigorchuk and Medynets studied algebraic and finite approximation properties of topological full groups~\cite{GM14} and gave presentations of their commutator subgroups in terms of local three-cycles~\cite{GM18}. Juschenko and Monod proved amenability for topological full groups of Cantor minimal $\mathbb Z$-systems~\cite{JM13}. Matui characterized the non-odometer case by the existence of a lamplighter subgroup in the commutator subgroup~\cite{Mat13}, and Matte Bon constructed minimal subshifts whose topological full groups contain Grigorchuk groups and subgroups of intermediate growth~\cite{MB15}.
	
	We study the two-sided subshift $(\Omega,S)$ defined by
	\[
	\vartheta(a)=aca,\qquad \vartheta(b)=d,\qquad
	\vartheta(c)=b,\qquad \vartheta(d)=c.
	\]
	Vorobets proved that this subshift is infinite and minimal~\cite{Vor10}, and subsequently described its relation with the first Grigorchuk group and obtained an explicit finite generating set for its topological full group in his preprint \emph{On the topological full group containing the Grigorchuk group}~\cite{Vor20}. General results describe much of the algebraic structure of topological full groups. To use them for a specific subshift, however, we need to understand its combinatorics and dynamics. For the system considered here, we compute the return words and construct an ordered Bratteli--Vershik model, from which we determine the ordered dimension group. We then use these computations and known results on topological full groups to describe the commutator subgroup, index kernel, and abelian quotients. The calculations show how these general results work for this particular minimal subshift.
	
	First, we show that the exact cylinder-separation constant is $N_4(\Omega)=12$. This gives generators for the commutator subgroup supported on cylinders of length $14$. We then compute return words for a nested family of cylinders. Along a suitable subsequence, these decompositions give stationary Kakutani--Rokhlin refinement data and a properly ordered Bratteli--Vershik model with incidence matrix
	\[
	F=\begin{pmatrix}2&2&2\\2&5&4\\1&2&3\end{pmatrix}.
	\]
	From this model we determine $K_0(\Omega,S)\cong\mathbb Z[1/8]\oplus\mathbb Z\oplus\mathbb Z$, including its positive cone and order unit. Applying Matui's index and signature homomorphisms, we obtain $[[S]]/[[S]]'\cong\mathbb Z\oplus(\mathbb Z/2\mathbb Z)^2$. We also describe explicit generators for the index kernel and the full group. Finally, a return map with two return times gives an explicit lamplighter subgroup inside the commutator subgroup. Together, these results describe several dynamical and algebraic invariants of the subshift.
	
	Section~\ref{sec:system} introduces the substitution system and computes the cylinder-separation constant. Section~\ref{sec:generators} applies this calculation to the commutator subgroup. Section~\ref{sec:return-words} develops the return-word structure, Kakutani--Rokhlin partitions and stationary Bratteli--Vershik model, while Section~\ref{sec:dimension-group} computes the ordered dimension group. Section~\ref{sec:quotients} derives the natural full-group quotients and further generators, and Section~\ref{sec:lamplighter} gives the explicit lamplighter construction.
	
	\section{The substitution system and short-overlap structure}
	\label{sec:system}
	
	We first set up the notation and recall the properties of the substitution that we will use.
	
	Let \(\mathcal{A}=\{a,b,c,d\}\), and consider the substitution
	\(\vartheta:\mathcal{A}\longrightarrow\mathcal{A}^{+}\) given by
	\[
	\vartheta(a)=aca,\qquad
	\vartheta(b)=d,\qquad
	\vartheta(c)=b,\qquad
	\vartheta(d)=c.
	\]
	Since $\vartheta(a)$ begins with $a$, the words $\vartheta^{n}(a)$ form an increasing sequence of prefixes. We denote the resulting one-sided fixed point by
	\[
	\xi=\lim_{n\to\infty}\vartheta^{n}(a).
	\]
	
	Let $\mathcal{L}_{\vartheta}$ be the collection of all finite words occurring in $\xi$, and define
	\[
	\Omega=
	\left\{
	x\in\mathcal{A}^{\mathbb{Z}}
	\;\middle|\;
	\text{every finite subword of }x\text{ belongs to }\mathcal{L}_{\vartheta}
	\right\}.
	\]
	We write
	\(S:\Omega\longrightarrow\Omega,\quad S(x)_i=x_{i+1}\)
	for the left shift. The system $(\Omega,S)$ is an infinite minimal subshift; see \cite{Vor10}. In particular, $\Omega$ is a Cantor space.
	
	We denote the language of $\Omega$ by $L(\Omega)$ and the set of words of length $n$ by $L_n(\Omega)$. For $x\in\Omega$ and integers $i\leq j$, we use the notation
	\(x_{[i,j]}=x_i x_{i+1}\cdots x_j.\)
	If $u,v$ are finite words such that $uv\in L(\Omega)$, we write
	\[
	[u\mathbin{\bullet}v]
	=
	\left\{
	x\in\Omega
	\;\middle|\;
	x_{[-|u|,-1]}=u,\;
	x_{[0,|v|-1]}=v
	\right\}.
	\]
	Thus the symbol $\bullet$ records the position between the coordinates $-1$ and $0$. In particular,
	\[
	[\mathbin{\bullet}w]
	=
	\left\{
	x\in\Omega
	\;\middle|\;
	x_{[0,|w|-1]}=w
	\right\}
	\]
	for $w\in L(\Omega)$.
	
	For $n\geq1$, set
	\[
	\omega_n:=\vartheta^{n-1}(a),
	\qquad
	\ell_n:=\vartheta^{n-1}(c).
	\]
	We will use these words to study return times and construct a Bratteli--Vershik model.
	
	\subsection{Combinatorial properties of the fixed point}
	\label{subsec:combinatorics}
	
	We use the following properties of $\omega_n$ and $\ell_n$ from Vorobets' description of the fixed point~\cite{Vor20}.
	
	\begin{proposition}
		\label{prop:vorobets-combinatorics}
		For every $n\geq1$, the following statements hold.
		\begin{enumerate}
			\item The sequence $(\ell_n)_{n\geq1}$ is periodic of period three:
			\[
			\ell_n=
			\begin{cases}
				c, & n\equiv1\pmod3,\\
				b, & n\equiv2\pmod3,\\
				d, & n\equiv0\pmod3.
			\end{cases}
			\]
			
			\item The words $\omega_n$ satisfy
			\[
			|\omega_n|=2^n-1,
			\qquad
			\omega_{n+1}=\omega_n\ell_n\omega_n.
			\]
			
			\item If $N=2^rK$, where $r\geq0$ and $K$ is odd, then
			\[
			\xi_N=
			\begin{cases}
				a, & r=0,\\
				\ell_r, & r\geq1.
			\end{cases}
			\]
			
			\item Every word in $L_{2^n}(\Omega)$ is a cyclic permutation of one of
			\[
			\omega_n b,\qquad
			\omega_n c,\qquad
			\omega_n d.
			\]
			
			\item Whenever $\omega_n\ell_n$ occurs in $\xi$, the block of length $2^n$ immediately following it is one of
			\[
			\omega_n b,\qquad
			\omega_n c,\qquad
			\omega_n d.
			\]
			Except at the initial occurrence in the one-sided fixed point, the same statement holds for the block immediately preceding it.
			
			\item Every occurrence of $\omega_n\ell_{n+1}$ in $\xi$ is immediately preceded and followed by $\omega_n\ell_n$.
			
			\item Every occurrence of
			\[
			\omega_{n+1}\ell_n
			=
			\omega_n\ell_n\omega_n\ell_n
			\]
			has, on each side, one of the two blocks
			\[
			\omega_n\ell_n\omega_n\ell_{n+1},
			\qquad
			\omega_n\ell_{n+1}\omega_n\ell_n.
			\]
		\end{enumerate}
	\end{proposition}
	
	\subsection{Cylinder separation and short overlaps}
	\label{subsec:separation}
	
	We next measure when a cylinder is disjoint from its first few shifts. This gives the cylinder length needed for the local full-group generators.
	
	\begin{definition}
		\label{def:cylinder-separation}
		Let $X\subseteq\mathcal{A}^{\mathbb Z}$ be an infinite minimal subshift with shift $T$, and let $k\geq1$. Define $N_k(X)$ to be the least positive integer $N$ such that
		\[
		[\mathbin{\bullet}w]\cap T^i([\mathbin{\bullet}w])=\varnothing
		\]
		for every $w\in L_N(X)$ and every $1\leq i\leq k$.
	\end{definition}
	
	\begin{lemma}
		\label{lem:separation-exists}
		For every infinite minimal subshift $X$ and every $k\geq1$, the integer $N_k(X)$ is well defined.
	\end{lemma}
	
	\begin{proof}
		Suppose otherwise. Then for arbitrarily large $N$ there are $w_N\in L_N(X)$, $i_N\in\{1,\ldots,k\}$, and
		\[
		x_N\in[\mathbin{\bullet}w_N]\cap T^{i_N}([\mathbin{\bullet}w_N]).
		\]
		After passing to a subsequence, we may assume that $i_N=i$ is fixed and $N\to\infty$. The two occurrences of $w_N$ imply
		\[
		(x_N)_j=(x_N)_{j+i},\qquad -i\leq j\leq N-i-1.
		\]
		Set $y_N=T^{\lfloor N/2\rfloor}(x_N)$. For each fixed $j\in\mathbb Z$, the displayed equality implies $(y_N)_j=(y_N)_{j+i}$ for all sufficiently large $N$. By compactness, a subsequence of $(y_N)$ converges to some $x\in X$. Taking the limit at each coordinate gives
		\(T^i(x)=x.\)
		Minimality would therefore make $X$ the finite orbit of $x$, contradicting the assumption that $X$ is infinite.
	\end{proof}
	
	For $(\Omega,S)$, we can compute this number exactly.
	
	\begin{proposition}
		\label{prop:omega-separation}
		For the subshift $(\Omega,S)$,
		\(N_4(\Omega)=12.\)
	\end{proposition}
	
	\begin{proof}
		The word
		\(w=acabacabaca\)
		belongs to $L_{11}(\Omega)$, while
		\(acabacabacabaca\in L_{15}(\Omega).\)
		Thus two occurrences of $w$ begin four positions apart, so
		\[
		[\mathbin{\bullet}w]\cap S^4([\mathbin{\bullet}w])\neq\varnothing.
		\]
		Hence $N_4(\Omega)>11$.
		
		Now suppose that $w\in L_{12}(\Omega)$ satisfies
		\[
		[\mathbin{\bullet}w]\cap S^i([\mathbin{\bullet}w])\neq\varnothing
		\]
		for some $1\leq i\leq4$. The overlap implies that $w$ has period $i$.
		
		By Proposition~\ref{prop:vorobets-combinatorics}(3), the fixed point alternates between $a$ and a letter of $\{b,c,d\}$, so no word in the language can have an odd period. Thus $i=2$ or $4$.
		
		If $i=2$, every length-$8$ subword of $w$ has period $2$. By Proposition~\ref{prop:vorobets-combinatorics}(4), such a word is a cyclic permutation of one of
		\[
		\omega_3b,\qquad
		\omega_3c,\qquad
		\omega_3d.
		\]
		Since $2\mid8$, cyclic permutation preserves period $2$. But
		\(\omega_3=acabaca,\)
		and each of the three displayed words begins with $acab$, whose second and fourth letters differ. This is impossible.
		
		If $i=4$, the two overlapping occurrences of $w$ extend to a word $z\in L_{16}(\Omega)$ of period $4$. By Proposition~\ref{prop:vorobets-combinatorics}(4), $z$ is a cyclic permutation of one of
		\[
		\omega_4b,\qquad
		\omega_4c,\qquad
		\omega_4d.
		\]
		Since $4\mid16$, period $4$ is again preserved by cyclic permutation. However,
		\(\omega_4=acabacadacabaca,\)
		and in each word $\omega_4\ell$, $\ell\in\{b,c,d\}$, the fourth letter is $b$ whereas the eighth is $d$. Hence none has period $4$.
		
		Therefore no word of length $12$ overlaps any of its first four positive translates, and
		\(N_4(\Omega)=12.\)
	\end{proof}
	
	\section{From short overlaps to full-group generators}
	\label{sec:generators}
	
	We now use the overlap result from Section~\ref{sec:system} to construct full-group generators. These generators act as local permutations of clopen cylinders.
	
	Let $X\subseteq\mathcal A^{\mathbb Z}$ be an infinite minimal subshift with shift $T$. Its topological full group is
	\[
	\llbracket T\rrbracket
	=
	\left\{
	g\in\operatorname{Homeo}(X)
	\;\middle|\;
	g(x)=T^{n_g(x)}(x)
	\text{ for some }n_g\in C(X,\mathbb Z)
	\right\},
	\]
	and we denote its commutator subgroup by $\llbracket T\rrbracket'$.
	
	If $U\subseteq X$ is clopen and $U\cap T(U)=\varnothing$, define
	\[
	\delta_U(x)=
	\begin{cases}
		T(x), & x\in U,\\
		T^{-1}(x), & x\in T(U),\\
		x, & \text{otherwise}.
	\end{cases}
	\]
	Thus $\delta_U$ is the involution exchanging $U$ and $T(U)$.
	
	If $U,T(U),T^2(U)$ are pairwise disjoint, define the local three-cycle
	\[
	\sigma_U(x)=
	\begin{cases}
		T(x), & x\in U\cup T(U),\\
		T^{-2}(x), & x\in T^2(U),\\
		x, & \text{otherwise}.
	\end{cases}
	\]
	Then
	\begin{equation}
		\label{eq:sigma-delta}
		\sigma_U=\delta_U\delta_{T(U)}.
	\end{equation}
	Such three-cycles belong to $\llbracket T\rrbracket'$. Matui proved finite generation of the commutator subgroup for minimal subshifts \cite[Theorem~5.4]{Mat06}, while Grigorchuk and Medynets obtained explicit presentations in terms of local three-cycles \cite{GM18}. The short-overlap constant introduced above allows these generators to be expressed directly in the original symbolic coordinates.
	
	\begin{proposition}
		\label{prop:explicit-generators}
		Let $X\subseteq\mathcal{A}^{\mathbb Z}$ be an infinite minimal subshift with shift $T$, and put
		\(n_0=N_4(X).\)
		Then
		\[
		\llbracket T\rrbracket'
		=
		\left\langle
		\sigma_{[w_1\mathbin{\bullet}w_2\cdots w_{n_0+2}]}
		\;\middle|\;
		w_1w_2\cdots w_{n_0+2}\in L_{n_0+2}(X)
		\right\rangle.
		\]
		In particular, the commutator subgroup has an explicit finite generating family determined by the language of $X$ at length $n_0+2$.
	\end{proposition}
	
	\begin{proof}
		Let
		\(\mathcal B=L_{n_0}(X)\)
		and let $\Phi:X\to\mathcal B^{\mathbb Z}$ be the $n_0$-block coding
		\(\Phi(x)_j=x_{[j,j+n_0-1]}.\)
		Its image $Y=\Phi(X)$ is a minimal subshift conjugate to $(X,T)$.
		
		Every word of length $5$ in $Y$ has five distinct letters. Indeed, if two of its letters at positions $p<q$ were equal, then the corresponding word $u\in L_{n_0}(X)$ would occur twice at distance
		\(1\leq q-p\leq4,\)
		and hence
		\[
		[\mathbin{\bullet}u]\cap T^{q-p}([\mathbin{\bullet}u])\neq\varnothing,
		\]
		contrary to $n_0=N_4(X)$.
		
		Thus $Y$ satisfies the separation hypothesis of Grigorchuk and Medynets, and \cite[Theorem~3.8]{GM18} gives
		\[
		\llbracket T\rrbracket'
		=
		\left\langle
		\sigma_{[A\mathbin{\bullet}BC]}
		\;\middle|\;
		ABC\in L_3(Y)
		\right\rangle.
		\]
		
		Now every $ABC\in L_3(Y)$ is uniquely obtained from a word
		\[
		w=w_1\cdots w_{n_0+2}\in L_{n_0+2}(X)
		\]
		by taking its three consecutive $n_0$-blocks. Under the conjugacy $\Phi$,
		\[
		\Phi^{-1}([A\mathbin{\bullet}BC])
		=
		[w_1\mathbin{\bullet}w_2\cdots w_{n_0+2}],
		\]
		and the corresponding local three-cycles are conjugate. Hence
		\[
		\llbracket T\rrbracket'
		=
		\left\langle
		\sigma_{[w_1\mathbin{\bullet}w_2\cdots w_{n_0+2}]}
		\;\middle|\;
		w\in L_{n_0+2}(X)
		\right\rangle.
		\]
	\end{proof}
	
	For the substitution considered here, Proposition~\ref{prop:omega-separation} makes the required symbolic scale completely explicit.
	
	\begin{corollary}
		\label{cor:omega-generators}
		For the subshift $(\Omega,S)$,
		\[
		\llbracket S\rrbracket'
		=
		\left\langle
		\sigma_{[w_1\mathbin{\bullet}w_2\cdots w_{14}]}
		\;\middle|\;
		w_1w_2\cdots w_{14}\in L_{14}(\Omega)
		\right\rangle.
		\]
	\end{corollary}
	
	\begin{proof}
		By Proposition~\ref{prop:omega-separation},
		\(N_4(\Omega)=12.\)
		The result therefore follows from Proposition~\ref{prop:explicit-generators}.
	\end{proof}
	
	\section{Return words, Kakutani--Rokhlin partitions, and a stationary Bratteli model}
	\label{sec:return-words}
	
	We next compute return words for the substitution. We use them to build nested Kakutani--Rokhlin partitions and a stationary ordered Bratteli--Vershik model. In particular, the decomposition of return words at successive levels will determine both the incidence matrix and the edge order of the resulting diagram.
	
	\subsection{Nested central cylinders and return words}
	
	For each $\ell\in\{b,c,d\}$, define a bi-infinite sequence
	\[
	\gamma^\ell_i=
	\begin{cases}
		\xi_i, & i\geq1,\\
		\ell, & i=0,\\
		\xi_{-i}, & i\leq-1.
	\end{cases}
	\]
	
	\begin{lemma}
		\label{lem:gamma}
		For every $\ell\in\{b,c,d\}$, the point $\gamma^\ell$ belongs to $\Omega$. Moreover, each $\omega_n$ is a palindrome. If
		\[
		\gamma:=\gamma^c,
		\]
		then, for every $n\geq1$,
		\[
		\gamma_{[-(2^n-1),-1]}=\omega_n,
		\qquad
		\gamma_{[1,2^n-1]}=\omega_n.
		\]
	\end{lemma}
	
	\begin{proof}
		By Proposition~\ref{prop:vorobets-combinatorics}(2),
		\[
		\omega_{n+1}=\omega_n\ell_n\omega_n.
		\]
		Since $\omega_1=a$, induction shows that every $\omega_n$ is a palindrome.
		
		Fix $\ell\in\{b,c,d\}$. Proposition~\ref{prop:vorobets-combinatorics}(1) implies that $\ell_n=\ell$ for infinitely many $n$. For each such $n$,
		\[
		\omega_n\ell\omega_n=\omega_{n+1}\in L(\Omega).
		\]
		Hence every finite block of $\gamma^\ell$ occurs in the language for all sufficiently large such $n$, and therefore $\gamma^\ell\in\Omega$.
		
		For $\gamma=\gamma^c$, the word $\omega_n$ occurs on both sides of the origin because $\omega_n$ is a prefix of $\xi$ and is palindromic. Since $|\omega_n|=2^n-1$, the displayed identities follow.
	\end{proof}
	
	For $n\geq1$, define the central cylinder
	\[
	U_n=[\omega_n\mathbin{\bullet}c\omega_n].
	\]
	
	\begin{lemma}
		\label{lem:nested-cylinders}
		The sequence $(U_n)_{n\geq1}$ is decreasing and
		\[
		\bigcap_{n\geq1}U_n=\{\gamma\}.
		\]
		Thus $(U_n)_{n\geq1}$ is a neighbourhood basis at $\gamma$.
	\end{lemma}
	
	\begin{proof}
		Since
		\[
		\omega_{n+1}=\omega_n\ell_n\omega_n,
		\]
		the word $\omega_n$ is both a prefix and a suffix of $\omega_{n+1}$. Hence the cylinder condition defining $U_{n+1}$ contains the one defining $U_n$, and
		\[
		U_{n+1}\subseteq U_n.
		\]
		
		If $x\in\bigcap_{n\geq1}U_n$, then $x$ agrees with $\gamma$ on
		\[
		[-(2^n-1),\,2^n-1]
		\]
		for every $n$. These intervals exhaust $\mathbb Z$, so $x=\gamma$.
	\end{proof}
	
	We use the following convention for return words. Let $X\subseteq\mathcal A^{\mathbb Z}$ be a minimal subshift and let $u,v$ be finite words with $uv\in L(X)$. A word $r$ is a return word to the marked word $u\mathbin{\bullet}v$ if $urv\in L(X)$, the next occurrence of $uv$ begins exactly after the letters of $r$, and no intermediate occurrence of $uv$ appears. Equivalently, if
	\[
	U=[u\mathbin{\bullet}v]
	\]
	and
	\[
	\tau_U(x)=\min\{j\geq1:T^j(x)\in U\},
	\]
	then the return word determined by $x\in U$ has length $\tau_U(x)$.
	
	For $n\geq1$, let $\mathcal R_n$ denote the set of return words to
	\[
	\omega_n\mathbin{\bullet}c\omega_n.
	\]
	
	\begin{proposition}
		\label{prop:return-words}
		For every $n\geq1$, the return-word set $\mathcal R_n$ is given by
		\[
		\mathcal R_n=
		\begin{cases}
			\left\{
			c\omega_n,\;
			c\omega_n b\omega_n,\;
			c\omega_n d\omega_n
			\right\},
			& n=3k+1,\quad k\geq0,\\[2mm]
			\left\{
			c\omega_{n+2},\;
			c\omega_{n+2}b\omega_{n+2},\;
			c\omega_{n+2}d\omega_{n+2}
			\right\},
			& n=3k+2,\quad k\geq0,\\[2mm]
			\left\{
			c\omega_{n+1},\;
			c\omega_{n+1}b\omega_{n+1},\;
			c\omega_{n+1}d\omega_{n+1}
			\right\},
			& n=3k,\quad k\geq1.
		\end{cases}
		\]
		
		In particular, for every $m\geq1$,
		\[
		\mathcal R_{3m-1}
		=
		\mathcal R_{3m}
		=
		\mathcal R_{3m+1}
		=
		\left\{
		c\omega_{3m+1},\;
		c\omega_{3m+1}b\omega_{3m+1},\;
		c\omega_{3m+1}d\omega_{3m+1}
		\right\}.
		\]
		
		Set
		\[
		n_m:=3m-2,
		\qquad
		V_m:=U_{n_m},
		\qquad m\geq1.
		\]
		Then the return words to $V_m$ are
		\[
		R_m=\left\{r_1^{(m)},r_2^{(m)},r_3^{(m)}\right\},
		\]
		where
		\[
		r_1^{(m)}=c\omega_{n_m},
		\qquad
		r_2^{(m)}=c\omega_{n_m}b\omega_{n_m},
		\qquad
		r_3^{(m)}=c\omega_{n_m}d\omega_{n_m},
		\]
		and
		\[
		|r_1^{(m)}|=2^{3m-2},
		\qquad
		|r_2^{(m)}|=|r_3^{(m)}|=2^{3m-1}.
		\]
	\end{proposition}
	
	\begin{proof}
		Recall that
		\(\omega_{n+1}=\omega_n\ell_n\omega_n\) by Proposition~\ref{prop:vorobets-combinatorics}(2)
		and that
		\[
		\ell_{3k+1}=c,\qquad
		\ell_{3k+2}=b,\qquad
		\ell_{3k+3}=d
		\]
		by Proposition~\ref{prop:vorobets-combinatorics}(1). For the case $n=1$, we use the cyclic convention $\ell_0:=d$. We consider the three possible residue classes of \(n\) modulo \(3\).

		We first record how to recognize consecutive returns to
		\(U_n=[\omega_n\mathbin{\bullet}c\omega_n]\).
		By Proposition~\ref{prop:vorobets-combinatorics}(3),
		an occurrence of \(\omega_n c\omega_n\) in the
		fixed point \(\xi\), centred at a position \(j\geq 2^n\),
		is characterized by
		\[
		2^n\mid j
		\qquad\text{and}\qquad
		\ell_{v_2(j)}=c,
		\]
		where \(v_2(j)\) denotes the exponent of \(2\) in \(j\).
		Indeed, the coordinates at distances
		\(1,\ldots,2^n-1\) from such a position agree
		with \(\omega_n\), while the central letter is
		\(\ell_{v_2(j)}\).
		
		Let \(a\in\{0,1,2\}\) be determined by
		\(n+a\equiv1\pmod3\).
		By Proposition~\ref{prop:vorobets-combinatorics}(1),
		the centres of these occurrences are precisely
		the positions
		\[
		j=2^{n+a}q,
		\qquad
		v_2(q)\equiv0\pmod3.
		\]
		All odd values of \(q\) satisfy this condition.
		Between two consecutive odd integers there is
		only one even integer, which may or may not
		satisfy it. Consequently, consecutive return
		positions are separated by either
		\[
		2^{n+a}
		\qquad\text{or}\qquad
		2^{n+a+1}.
		\]
		This also shows that there can be no intermediate
		return between the consecutive occurrences
		identified in the cylinder decompositions below.

		The numbers above the equality signs in the following calculations refer to the corresponding parts of Proposition~\ref{prop:vorobets-combinatorics}.
		
		\textbf{Case 1:} \(n=3k+1\), where \(k\geq0\). In this case \(c=\ell_n\).
		\begin{align*}
			[\omega_n\mathbin{\bullet} \ell_n\omega_n]
			&\overset{\scriptscriptstyle (5)}{=}
			[\omega_n\mathbin{\bullet} \ell_n
			\omega_n\ell_{n-1}]
			\sqcup
			[\omega_n\mathbin{\bullet} \ell_n
			\omega_n\ell_n]
			\sqcup
			[\omega_n\mathbin{\bullet} \ell_n
			\omega_n\ell_{n+1}]
			\\
			&\overset{\scriptscriptstyle (7)}{=}
			[\omega_n\mathbin{\bullet} \ell_n
			\omega_n\ell_{n-1}\omega_{n}\ell_n]
			\sqcup
			[\omega_n\mathbin{\bullet} \ell_n
			\omega_n\ell_n]
			\sqcup
			[\omega_n\mathbin{\bullet} \ell_n
			\omega_n\ell_{n+1}]
			\\
			&\overset{\scriptscriptstyle (5)}{=}
			[\omega_n\mathbin{\bullet} \ell_n
			\omega_n\ell_{n-1}\omega_{n}\ell_n\omega_{n}]
			\sqcup
			[\omega_n\mathbin{\bullet} \ell_n
			\omega_n\ell_n]
			\sqcup
			[\omega_n\mathbin{\bullet} \ell_n
			\omega_n\ell_{n+1}]
			\\
			&\overset{\scriptscriptstyle (1)}{=}
			[\omega_n\mathbin{\bullet} c
			\omega_n d \omega_{n}\ell_{n}\omega_{n}]
			\sqcup
			[\omega_n\mathbin{\bullet} \ell_n
			\omega_n\ell_n]
			\sqcup
			[\omega_n\mathbin{\bullet} \ell_n
			\omega_n\ell_{n+1}]
			\\
			&\overset{\scriptscriptstyle (5)}{=}
			[\omega_n\mathbin{\bullet} c
			\omega_n d \omega_{n}\ell_{n}\omega_{n}]
			\sqcup
			[\omega_n\mathbin{\bullet} \ell_n
			\omega_n\ell_n\omega_n]
			\sqcup
			[\omega_n\mathbin{\bullet} \ell_n
			\omega_n\ell_{n+1}]
			\\
			&\overset{\scriptscriptstyle (1)}{=}
			[\omega_n\mathbin{\bullet} c
			\omega_n d \omega_{n}\ell_{n}\omega_{n}]
			\sqcup
			[\omega_n\mathbin{\bullet}
			c\omega_n
			\ell_n\omega_n]
			\sqcup
			[\omega_n\mathbin{\bullet} \ell_n
			\omega_n\ell_{n+1}]
			\\
			&\overset{\scriptscriptstyle (6)}{=}
			[\omega_n\mathbin{\bullet} c
			\omega_n d \omega_{n}\ell_{n}\omega_{n}]
			\sqcup
			[\omega_n\mathbin{\bullet}
			c\omega_n
			\ell_n\omega_n]\sqcup
			[\omega_n\mathbin{\bullet} \ell_n
			\omega_n\ell_{n+1}\omega_n \ell_n]
			\\
			&\overset{\scriptscriptstyle (5)}{=}
			[\omega_n\mathbin{\bullet} c
			\omega_n d \omega_{n}\ell_{n}\omega_{n}]
			\sqcup
			[\omega_n\mathbin{\bullet}
			c\omega_n
			\ell_n\omega_n]\sqcup
			[\omega_n\mathbin{\bullet} \ell_n
			\omega_n\ell_{n+1}\omega_n \ell_n\omega_n]
			\\
			&\overset{\scriptscriptstyle (1)}{=}
			[\omega_n\mathbin{\bullet} c
			\omega_n d \omega_{n}\ell_{n}\omega_{n}]
			\sqcup
			[\omega_n\mathbin{\bullet}
			c\omega_n
			\ell_n\omega_n]
			\sqcup
			[\omega_n\mathbin{\bullet} c
			\omega_n b \omega_{n}\ell_n
			\omega_n]
		\end{align*}
		
		The blocks defining the three branches are exactly the words read between two consecutive
		occurrences of the marked word \(\omega_n\mathbin{\bullet} c\omega_n\). Hence
		\(\mathcal R_n=\left\{
		c
		\omega_n d \omega_{n},\,
		c\omega_n,\,
		c
		\omega_n b \omega_{n}
		\right\}.\)

		\raggedbottom
		
		\textbf{Case 2:} \(n=3k+2\), where \(k\geq0\). In this case
		\(c=\ell_{n-1}\).
		\begin{align*}
			[\omega_n\mathbin{\bullet} \ell_{n-1}\omega_n]
			&\overset{\scriptscriptstyle (7)}{=}[\omega_n\mathbin{\bullet} \ell_{n-1}
			\omega_{n}\ell_n]
			\\
			&\overset{\scriptscriptstyle (5)}{=}
			[\omega_n\mathbin{\bullet} \ell_{n-1}
			\omega_{n}\ell_{n}\omega_{n}\ell_{n-1}]
			\sqcup
			[\omega_n\mathbin{\bullet} \ell_{n-1}
			\omega_{n}\ell_{n}\omega_{n}\ell_n]
			\\
			&\sqcup
			[\omega_n\mathbin{\bullet} \ell_{n-1}
			\omega_{n}\ell_{n}\omega_{n}\ell_{n+1}]
			\\
			&\overset{\scriptscriptstyle (2)}{=}
			[\omega_n\mathbin{\bullet} \ell_{n-1}
			\omega_{n+1}\ell_{n-1}]
			\sqcup
			[\omega_n\mathbin{\bullet} \ell_{n-1}\omega_{n+1}\ell_n]
			\\
			&\sqcup
			[\omega_n\mathbin{\bullet} \ell_{n-1}
			\omega_{n+1}\ell_{n+1}]
			\\
			&\overset{\scriptscriptstyle (1)}{=}
			[\omega_n\mathbin{\bullet} \ell_{n-1}
			\omega_{n+1}\ell_{n+2}]
			\sqcup
			[\omega_n\mathbin{\bullet} \ell_{n-1}\omega_{n+1}\ell_n]
			\\
			&\sqcup
			[\omega_n\mathbin{\bullet} \ell_{n-1}
			\omega_{n+1}\ell_{n+1}]
			\\
			&\overset{\scriptscriptstyle (6)}{=}
			\emptyset
			\sqcup
			[\omega_n\mathbin{\bullet} \ell_{n-1}\omega_{n+1}\ell_n]
			\sqcup
			[\omega_n\mathbin{\bullet} \ell_{n-1}
			\omega_{n+1}\ell_{n+1}]
			\\
			&\overset{\scriptscriptstyle (7)}{=}
			\emptyset
			\sqcup
			[\omega_n\mathbin{\bullet} \ell_{n-1}
			\omega_{n+1}\ell_{n+1}]=[\omega_n\mathbin{\bullet} \ell_{n-1}
			\omega_{n+1}\ell_{n+1}]
		\end{align*}
		So we obtain \([\omega_n\mathbin{\bullet} \ell_{n-1}\omega_n]=[\omega_n\mathbin{\bullet} \ell_{n-1}
		\omega_{n+1}\ell_{n+1}].\)
		\begin{align*}
			[\omega_n\mathbin{\bullet} \ell_{n-1}\omega_n]
			&=[\omega_n\mathbin{\bullet} \ell_{n-1}
			\omega_{n+1}\ell_{n+1}]\overset{\scriptscriptstyle (5)}{=}[\omega_n\mathbin{\bullet} \ell_{n-1}
			\omega_{n+1}\ell_{n+1}\omega_{n+1}]
			\\
			&\overset{\scriptscriptstyle (2)}{=}[\omega_n\mathbin{\bullet} \ell_{n-1}
			\omega_{n+2}]
			\\
			&\overset{\scriptscriptstyle (5)}{=}
			[\omega_n\mathbin{\bullet} \ell_{n-1}
			\omega_{n+2}\ell_{n-1}]
			\sqcup
			[\omega_n\mathbin{\bullet} \ell_{n-1}
			\omega_{n+2}\ell_n]
			\\
			&\sqcup
			[\omega_n\mathbin{\bullet} \ell_{n-1}
			\omega_{n+2}\ell_{n+1}]
		\end{align*}
		Now we determine separately the return words of these three types:
		
		\textbf{i)} \begin{align*}
			[\omega_n\mathbin{\bullet} \ell_{n-1}
			\omega_{n+2}\ell_{n-1}]
			&\overset{\scriptscriptstyle (1)}{=}
			[\omega_n\mathbin{\bullet} \ell_{n-1}
			\omega_{n+2}\ell_{n+2}]
			\\
			&\overset{\scriptscriptstyle (5)}{=}
			[\omega_n\mathbin{\bullet} \ell_{n-1}
			\omega_{n+2}\ell_{n+2}\omega_{n+2}]
			\\
			&\overset{\scriptscriptstyle (2)}{=}
			[\omega_n\mathbin{\bullet} \ell_{n-1}
			\omega_{n+2}\ell_{n+2}\omega_{n}\ell_{n}\omega_{n}\ell_{n+1}\omega_{n+1}]
			\\
			&\overset{\scriptscriptstyle (1)}{=}
			[\omega_n\mathbin{\bullet} \ell_{n-1}
			\omega_{n+2}\ell_{n-1}\omega_{n}\ell_{n}\omega_{n}\ell_{n+1}\omega_{n+1}]
			\\
			&\overset{\scriptscriptstyle (5)}{=}
			[\omega_n\mathbin{\bullet} \ell_{n-1}
			\omega_{n+2}\ell_{n-1}\omega_{n}]\overset{\scriptscriptstyle (1)}{=}
			[\omega_n\mathbin{\bullet} c
			\omega_{n+2}\ell_{n-1}\omega_{n}]
		\end{align*}
		\textbf{ii)} \begin{align*}
			[\omega_n\mathbin{\bullet} \ell_{n-1}
			\omega_{n+2}\ell_{n}]
			&\overset{\scriptscriptstyle (1)}{=}
			[\omega_n\mathbin{\bullet} \ell_{n-1}
			\omega_{n+2}\ell_{n+3}]
			\\
			&\overset{\scriptscriptstyle (6)}{=}
			[\omega_n\mathbin{\bullet} \ell_{n-1}
			\omega_{n+2}\ell_{n+3}\omega_{n+2}\ell_{n+2}]
			\\
			&\overset{\scriptscriptstyle (5)}{=}
			[\omega_n\mathbin{\bullet} \ell_{n-1}
			\omega_{n+2}\ell_{n+3}\omega_{n+2}\ell_{n+2}\omega_{n+2}]
			\\
			&\overset{\scriptscriptstyle (2)}{=}
			[\omega_n\mathbin{\bullet} \ell_{n-1}
			\omega_{n+2}\ell_{n+3}\omega_{n+2}\ell_{n+2}\omega_{n}\ell_{n}\omega_{n}\ell_{n+1}\omega_{n+1}]
			\\
			&\overset{\scriptscriptstyle (1)}{=}
			[\omega_n\mathbin{\bullet} \ell_{n-1}
			\omega_{n+2}\ell_{n+3}\omega_{n+2}\ell_{n-1}\omega_{n}\ell_{n}\omega_{n}\ell_{n+1}\omega_{n+1}]
			\\
			&\overset{\scriptscriptstyle (5)}{=}
			[\omega_n\mathbin{\bullet} \ell_{n-1}
			\omega_{n+2}\ell_{n+3}\omega_{n+2}\ell_{n-1}\omega_{n}]
			\\
			&\overset{\scriptscriptstyle (1)}{=}
			[\omega_n\mathbin{\bullet} c
			\omega_{n+2} b \omega_{n+2}\ell_{n-1}\omega_{n}]
		\end{align*}
		\textbf{iii)} \begin{align*}
			[\omega_n\mathbin{\bullet} \ell_{n-1}
			\omega_{n+2}\ell_{n+1}]
			&\overset{\scriptscriptstyle (7)}{=}
			[\omega_n\mathbin{\bullet} \ell_{n-1}
			\omega_{n+2}\ell_{n+1}\omega_{n+2}\ell_{n+2}]
			\\
			&\overset{\scriptscriptstyle (5)}{=}
			[\omega_n\mathbin{\bullet} \ell_{n-1}
			\omega_{n+2}\ell_{n+1}\omega_{n+2}\ell_{n+2}\omega_{n+2}]
			\\
			&\overset{\scriptscriptstyle (2)}{=}
			[\omega_n\mathbin{\bullet} \ell_{n-1}
			\omega_{n+2}\ell_{n+1}\omega_{n+2}\ell_{n+2}\omega_{n}\ell_{n}\omega_{n}\ell_{n+1}\omega_{n+1}]
			\\
			&\overset{\scriptscriptstyle (1)}{=}
			[\omega_n\mathbin{\bullet} \ell_{n-1}
			\omega_{n+2}\ell_{n+1}\omega_{n+2}\ell_{n-1}\omega_{n}\ell_{n}\omega_{n}\ell_{n+1}\omega_{n+1}]
			\\
			&\overset{\scriptscriptstyle (5)}{=}
			[\omega_n\mathbin{\bullet} \ell_{n-1}
			\omega_{n+2}\ell_{n+1}\omega_{n+2}\ell_{n-1}\omega_{n}]
			\\
			&\overset{\scriptscriptstyle (1)}{=}
			[\omega_n\mathbin{\bullet} c
			\omega_{n+2} d \omega_{n+2}\ell_{n-1}\omega_{n}]
		\end{align*}

		The blocks defining the three branches are exactly the words read between two consecutive
		occurrences of the marked word \(\omega_n\mathbin{\bullet} c\omega_n\). Hence
		\[
		\mathcal R_n=
		\left\{
		c
		\omega_{n+2},\,
		c
		\omega_{n+2} b \omega_{n+2},\,
		c
		\omega_{n+2} d \omega_{n+2}
		\right\}.
		\]
		
		\noindent\textbf{Case 3:} $n=3k$, where $k\geq 1$. In this case, $c=\ell_{n+1}$.
		
		By Proposition~\ref{prop:vorobets-combinatorics}(6), every occurrence of $\omega_n c$ is immediately preceded and followed by $\omega_n\ell_n$. In particular, the block preceding $\omega_n c$ extends the left-hand side of the marked word to
		\[
		\omega_n\ell_n\omega_n=\omega_{n+1}.
		\]
		On the right, the same property forces $\omega_n\ell_n$ immediately after $\omega_n c$. Proposition~\ref{prop:vorobets-combinatorics}(5) then forces another copy of $\omega_n$ after $\omega_n\ell_n$. Thus
		\[
		[\omega_n\mathbin{\bullet} c\omega_n]
		\subseteq
		[\omega_{n+1}\mathbin{\bullet} c\omega_{n+1}].
		\]
		The reverse inclusion follows from the fact that $\omega_n$ is both a prefix and a suffix of $\omega_{n+1}$. Therefore
		\[
		[\omega_n\mathbin{\bullet} c\omega_n]
		=
		[\omega_{n+1}\mathbin{\bullet} c\omega_{n+1}].
		\]
		Consequently, $\mathcal R_n=\mathcal R_{n+1}$. Since $n+1\equiv 1\pmod 3$, Case 1 gives
		\[
		\mathcal R_n
		=
		\{c\omega_{n+1},\,
		c\omega_{n+1}b\omega_{n+1},\,
		c\omega_{n+1}d\omega_{n+1}\}.
		\]
		
		The three formulas imply, for every $m\geq1$,
		\[
		\mathcal R_{3m-1}
		=
		\mathcal R_{3m}
		=
		\mathcal R_{3m+1},
		\]
		with the common value stated in the proposition.
		
		We now pass to
		\[
		n_m=3m-2.
		\]
		Since $n_m\equiv1\pmod3$, Case 1 gives
		\[
		R_m
		=
		\mathcal R_{n_m}
		=
		\left\{
		c\omega_{n_m},\;
		c\omega_{n_m}b\omega_{n_m},\;
		c\omega_{n_m}d\omega_{n_m}
		\right\}.
		\]
		This is the asserted family
		\[
		\{r_1^{(m)},r_2^{(m)},r_3^{(m)}\}.
		\]
		
		Finally, using
		\[
		|\omega_{n_m}|=2^{n_m}-1,
		\]
		we obtain
		\[
		|r_1^{(m)}|
		=
		1+|\omega_{n_m}|
		=
		2^{n_m}
		=
		2^{3m-2},
		\]
		whereas
		\[
		|r_2^{(m)}|
		=
		|r_3^{(m)}|
		=
		2|\omega_{n_m}|+2
		=
		2^{n_m+1}
		=
		2^{3m-1}.
		\]
	\end{proof}
	
	This is why we choose the subsequence $n_m=3m-2$. The return-word sets agree at three consecutive levels, and the refinement along this subsequence is stationary.
	
	For $i\in\{1,2,3\}$, define
	\[
	V_i^{(m)}
	=
	\left[
	\omega_{n_m}
	\mathbin{\bullet}
	r_i^{(m)}c\omega_{n_m}
	\right].
	\]
	Thus $V_i^{(m)}$ consists of those points of $V_m$ whose first return to $V_m$ is described by $r_i^{(m)}$.
	
	\begin{proposition}
		\label{prop:KR-partitions}
		For every $m\geq1$,
		\[
		V_m=V_1^{(m)}\sqcup V_2^{(m)}\sqcup V_3^{(m)}.
		\]
		Moreover,
		\[
		\mathcal P_m
		=
		\left\{
		S^j(V_i^{(m)})
		\;\middle|\;
		i\in\{1,2,3\},
		\;
		0\leq j<|r_i^{(m)}|
		\right\}
		\]
		is a Kakutani--Rokhlin partition of $\Omega$ over the base $V_m$.
		
		It consists of three towers with respective heights
		\[
		2^{3m-2},
		\qquad
		2^{3m-1},
		\qquad
		2^{3m-1}.
		\]
	\end{proposition}
	
	\begin{proof}
		By Proposition~\ref{prop:return-words}, $R_m$ is the set of return words to $V_m$. Hence every point of $V_m$ has precisely one of the three first-return descriptions
		\[
		r_1^{(m)},\qquad
		r_2^{(m)},\qquad
		r_3^{(m)},
		\]
		and therefore
		\[
		V_m=V_1^{(m)}\sqcup V_2^{(m)}\sqcup V_3^{(m)}.
		\]
		
		If $x\in V_i^{(m)}$, then the next visit of $x$ to $V_m$ occurs after exactly $|r_i^{(m)}|$ iterates. Thus
		\[
		V_i^{(m)},\;
		S(V_i^{(m)}),\ldots,
		S^{|r_i^{(m)}|-1}(V_i^{(m)})
		\]
		are the levels of the corresponding return tower.
		
		Levels in the same tower are disjoint by the definition of first return. Levels in different towers are disjoint as well: otherwise a point would have two different first-return descriptions to $V_m$.
		
		To show that these towers cover $\Omega$, take $x\in\Omega$. Since $S^{-1}$ is minimal, some backward iterate of $x$ belongs to $V_m$. Choose the least $n\geq0$ such that
		\[
		S^{-n}(x)\in V_m
		\]
		and put
		\[
		y=S^{-n}(x).
		\]
		By minimality of $n$, the point $y$ does not return to $V_m$ during its first $n$ iterates. Hence
		\[
		0\leq n<\tau_{V_m}(y).
		\]
		Since $y$ belongs to exactly one $V_i^{(m)}$, the point
		\[
		x=S^n(y)
		\]
		belongs to exactly one level of one of the three towers. Therefore
		\[
		\Omega
		=
		\bigsqcup_{i=1}^{3}
		\bigsqcup_{j=0}^{|r_i^{(m)}|-1}
		S^j(V_i^{(m)}).
		\]
		Thus $\mathcal P_m$ is a Kakutani--Rokhlin partition over $V_m$.
		
		The tower heights are the lengths of the corresponding return words, which are given by Proposition~\ref{prop:return-words}.
	\end{proof}
	
	\subsection{Stationary refinement of the return words}
	
	To refine $\mathcal P_m$ to $\mathcal P_{m+1}$, we decompose each return word at level $m+1$ into return words at level $m$.
	
	\begin{lemma}
		\label{lem:return-refinement}
		For every $m\geq1$,
		\[
		\begin{aligned}
			r_1^{(m+1)}
			&=
			r_1^{(m)}
			r_2^{(m)}
			r_3^{(m)}
			r_2^{(m)}
			r_1^{(m)},\\
			r_2^{(m+1)}
			&=
			r_1^{(m)}
			r_2^{(m)}
			r_3^{(m)}
			r_2^{(m)}
			r_2^{(m)}
			r_2^{(m)}
			r_3^{(m)}
			r_2^{(m)}
			r_1^{(m)},\\
			r_3^{(m+1)}
			&=
			r_1^{(m)}
			r_2^{(m)}
			r_3^{(m)}
			r_2^{(m)}
			r_3^{(m)}
			r_2^{(m)}
			r_3^{(m)}
			r_2^{(m)}
			r_1^{(m)}.
		\end{aligned}
		\]
	\end{lemma}
	
	\begin{proof}
		By Proposition~\ref{prop:vorobets-combinatorics}(2),
		\[
		\omega_{n+1}=\omega_n\ell_n\omega_n,
		\]
		while Proposition~\ref{prop:vorobets-combinatorics}(1) gives
		\[
		\ell_{3m-2}=c,\qquad
		\ell_{3m-1}=b,\qquad
		\ell_{3m}=d.
		\]
		Recall also that
		\[
		r_1^{(m)}=c\omega_{3m-2},
		\qquad
		r_2^{(m)}=c\omega_{3m-2}b\omega_{3m-2},
		\qquad
		r_3^{(m)}=c\omega_{3m-2}d\omega_{3m-2}.
		\]
		
		Put
		\[
		W=\omega_{3m-2}.
		\]
		Applying the recursive identity successively gives
		\[
		\omega_{3m-1}=WcW,
		\]
		then
		\[
		\omega_{3m}
		=
		\omega_{3m-1}b\omega_{3m-1}
		=
		WcWbWcW,
		\]
		and finally
		\[
		\omega_{3m+1}
		=
		\omega_{3m}d\omega_{3m}
		=
		WcWbWcWdWcWbWcW.
		\]
		
		For the first return word at level $m+1$,
		\[
		\begin{aligned}
			r_1^{(m+1)}
			&=c\omega_{3m+1}\\
			&=(cW)(cWbW)(cWdW)(cWbW)(cW)\\
			&=
			r_1^{(m)}
			r_2^{(m)}
			r_3^{(m)}
			r_2^{(m)}
			r_1^{(m)}.
		\end{aligned}
		\]
		
		For the second return word,
		\[
		r_2^{(m+1)}=c\omega_{3m+1}b\omega_{3m+1}.
		\]
		Substituting the expansion of $\omega_{3m+1}$ yields
		\[
		\begin{aligned}
			r_2^{(m+1)}
			={}&(cW)(cWbW)(cWdW)(cWbW)\\
			&\quad\cdot(cWbW)(cWbW)(cWdW)(cWbW)(cW)\\
			={}&
			r_1^{(m)}
			r_2^{(m)}
			r_3^{(m)}
			r_2^{(m)}
			r_2^{(m)}
			r_2^{(m)}
			r_3^{(m)}
			r_2^{(m)}
			r_1^{(m)}.
		\end{aligned}
		\]
		
		Similarly,
		\[
		r_3^{(m+1)}=c\omega_{3m+1}d\omega_{3m+1},
		\]
		and the same expansion gives
		\[
		\begin{aligned}
			r_3^{(m+1)}
			={}&(cW)(cWbW)(cWdW)(cWbW)\\
			&\quad\cdot(cWdW)(cWbW)(cWdW)(cWbW)(cW)\\
			={}&
			r_1^{(m)}
			r_2^{(m)}
			r_3^{(m)}
			r_2^{(m)}
			r_3^{(m)}
			r_2^{(m)}
			r_3^{(m)}
			r_2^{(m)}
			r_1^{(m)}.
		\end{aligned}
		\]
		This proves all three refinement identities.
	\end{proof}
	
	\subsection{The stationary Bratteli--Vershik model}
	\label{subsec:bratteli}
	
	We now construct an ordered Bratteli diagram from these partitions. We use the correspondence of Herman, Putnam and Skau~\cite{HermanPutnamSkau1992}; see also \cite[Chapters~4--5]{Put18}. The role of return-word decompositions in constructing stationary models for substitution minimal systems is discussed by Durand, Host and Skau~\cite{DurandHostSkau1999}. Here the refinement data and edge order are obtained directly from Lemma~\ref{lem:return-refinement}. At level $m$, the three towers of $\mathcal P_m$ give the three vertices. Each occurrence of a level-$m$ return word in the decomposition of a level-$(m+1)$ return word gives an edge, and the left-to-right order of these factors determines the order of the incoming edges.
	
	\begin{theorem}
		\label{thm:bratteli-model}
		The sequence $(\mathcal P_m)_{m\geq1}$ determines a stationary properly ordered Bratteli diagram
		\[
		\mathcal B=(\mathcal V,\mathcal E,\leq)
		\]
		whose Bratteli--Vershik system is conjugate to $(\Omega,S)$.
		
		The vertex sets are
		\[
		\mathcal V_0=\{v_0\},
		\qquad
		\mathcal V_m
		=
		\{v_1^{(m)},v_2^{(m)},v_3^{(m)}\},
		\qquad m\geq1,
		\]
		where $v_i^{(m)}$ corresponds to the tower determined by $r_i^{(m)}$.
		
		The initial incidence matrix is
		\[
		F_1=\begin{pmatrix}2&4&4\end{pmatrix},
		\]
		and the incidence matrix at every subsequent level is
		\[
		F=
		\begin{pmatrix}
			2&2&2\\
			2&5&4\\
			1&2&3
		\end{pmatrix}.
		\]
		
		The increasing orders of the edges entering
		\[
		v_1^{(m+1)},\qquad
		v_2^{(m+1)},\qquad
		v_3^{(m+1)}
		\]
		are encoded, respectively, by
		\[
		(1,2,3,2,1),
		\]
		\[
		(1,2,3,2,2,2,3,2,1),
		\]
		and
		\[
		(1,2,3,2,3,2,3,2,1),
		\]
		where an entry $i$ denotes an edge whose source is $v_i^{(m)}$.
	\end{theorem}
	
	\begin{proof}
		By Proposition~\ref{prop:KR-partitions}, each partition $\mathcal P_m$ has three towers, giving the vertices
		\[
		v_1^{(m)},\qquad
		v_2^{(m)},\qquad
		v_3^{(m)}.
		\]
		At the first level the tower heights are
		\[
		2,\qquad4,\qquad4,
		\]
		so
		\[
		F_1=\begin{pmatrix}2&4&4\end{pmatrix}.
		\]
		
		Lemma~\ref{lem:return-refinement} gives the complete refinement data. Counting the occurrences of
		\[
		r_1^{(m)},\qquad
		r_2^{(m)},\qquad
		r_3^{(m)}
		\]
		in
		\[
		r_1^{(m+1)},\qquad
		r_2^{(m+1)},\qquad
		r_3^{(m+1)}
		\]
		gives, respectively,
		\[
		(2,2,1),
		\qquad
		(2,5,2),
		\qquad
		(2,4,3).
		\]
		Thus, with source vertices indexing rows and range vertices indexing columns,
		\[
		F=
		\begin{pmatrix}
			2&2&2\\
			2&5&4\\
			1&2&3
		\end{pmatrix}.
		\]
		
		Reading the factors in Lemma~\ref{lem:return-refinement} from left to right gives the stated edge orders. The multiplicities and orders do not depend on $m$, so the ordered diagram is stationary from the second level on.
		
		All entries of $F$ are positive, so the diagram is simple. By Lemma~\ref{lem:return-refinement}, every ordered list of incoming edges starts and ends with an edge from vertex $1$. Thus a minimal path, and likewise a maximal path, must pass through vertex $1$ at every level. The path is therefore unique in each case, so the diagram is properly ordered.
		
		Finally,
		\[
		V_{m+1}\subseteq V_m,
		\qquad
		\bigcap_{m\geq1}V_m=\{\gamma\},
		\]
		by Lemma~\ref{lem:nested-cylinders}, while
		\[
		|\omega_{3m-2}|\longrightarrow\infty.
		\]
		Put $L_m=|\omega_{n_m}|$. The cylinder defining $V_i^{(m)}$ fixes the coordinates from $-L_m$ through $|r_i^{(m)}|+L_m$. Hence every atom $S^j(V_i^{(m)})$, where $0\leq j<|r_i^{(m)}|$, fixes all coordinates in $[-L_m,L_m]$. Since $L_m\to\infty$, these partitions generate the topology of $\Omega$. The standard Kakutani--Rokhlin construction therefore yields a conjugacy
		\[
		(\Omega,S)\cong(X_{\mathcal B},\varphi_{\mathcal B})
		\]
		sending $\gamma$ to the unique minimal path.
	\end{proof}
	
	\section{The ordered dimension group}
	\label{sec:dimension-group}
	
	We use the model from Theorem~\ref{thm:bratteli-model} to compute the ordered dimension group of $(\Omega,S)$. For a Cantor minimal system $(X,T)$, recall that
	\[
	K_0(X,T)
	=
	C(X,\mathbb Z)
	\big/
	\{f-f\circ T^{-1}:f\in C(X,\mathbb Z)\},
	\]
	equipped with the positive cone induced by nonnegative functions and with order unit $[1_X]$. For a properly ordered Bratteli--Vershik model, this ordered group is naturally identified with the ordered direct limit determined by the incidence matrices; see Herman, Putnam and Skau~\cite{HermanPutnamSkau1992} and \cite{Put18}. For stationary models associated with substitution minimal systems, this gives an explicit route to the dimension group, as developed by Durand, Host and Skau~\cite{DurandHostSkau1999}.
	
	For the stationary diagram of Theorem~\ref{thm:bratteli-model}, the incidence matrix is
	\[
	F=
	\begin{pmatrix}
		2&2&2\\
		2&5&4\\
		1&2&3
	\end{pmatrix}.
	\]
	Since source vertices index rows of $F$ and range vertices index columns, the connecting homomorphism on column vectors is
	\[
	A=F^T=
	\begin{pmatrix}
		2&2&1\\
		2&5&2\\
		2&4&3
	\end{pmatrix}.
	\]
	Consequently,
	\[
	K_0(\Omega,S)
	\cong
	\varinjlim
	\left(
	\mathbb Z^3
	\xrightarrow{A}
	\mathbb Z^3
	\xrightarrow{A}
	\mathbb Z^3
	\xrightarrow{A}
	\cdots
	\right).
	\]
	The order unit is represented at the first stationary level by the tower-height vector
	\[
	h^{(1)}
	=
	\begin{pmatrix}
		2\\
		4\\
		4
	\end{pmatrix},
	\qquad
	Ah^{(1)}=8h^{(1)}.
	\]
	
	\begin{theorem}
		\label{thm:dimension-group}
		As an ordered abelian group with order unit,
		\[
		K_0(\Omega,S)
		\cong
		\left(
		\mathbb Z[1/8]\oplus\mathbb Z\oplus\mathbb Z,\,
		G^+,\,
		(2,0,0)
		\right),
		\]
		where
		\[
		G^+
		=
		\{0\}
		\cup
		\left\{
		(r,m,n)\in
		\mathbb Z[1/8]\oplus\mathbb Z\oplus\mathbb Z
		\;\middle|\;
		7r+2m+n>0
		\right\}.
		\]
		In particular,
		\[
		K_0(\Omega,S)
		\cong
		\mathbb Z[1/8]\oplus\mathbb Z\oplus\mathbb Z
		\]
		as an abelian group.
	\end{theorem}
	
	\begin{proof}
		Since
		\(\det A=8,\)
		the matrix $A$ is invertible over $\mathbb Q$, and the direct limit can be realized as
		\[
		G_A
		=
		\bigcup_{k\geq0}A^{-k}\mathbb Z^3
		\subseteq
		\mathbb Q^3.
		\]
		Under this realization, an element represented by $z\in\mathbb Z^3$ at level $k$ corresponds to $A^{-k}z$.
		
		The matrix $A$ has two independent integral left eigenvectors for the eigenvalue $1$:
		\[
		\lambda_1=(-2,1,0),
		\qquad
		\lambda_2=(-2,0,1),
		\]
		since
		\[
		\lambda_1A=\lambda_1,
		\qquad
		\lambda_2A=\lambda_2.
		\]
		Thus the two integer-valued quantities
		\(x_2-2x_1, \qquad x_3-2x_1\)
		are invariant under the connecting map. This suggests the coordinate transformation
		\[
		\Psi(x_1,x_2,x_3)
		=
		(x_1,x_2-2x_1,x_3-2x_1).
		\]
		Its matrix is
		\[
		P=
		\begin{pmatrix}
			1&0&0\\
			-2&1&0\\
			-2&0&1
		\end{pmatrix},
		\qquad
		\det P=1,
		\]
		so $\Psi$ is unimodular and therefore preserves the integer lattice. Its inverse is
		\(\Psi^{-1}(r,m,n)=(r,m+2r,n+2r).\)
		
		In the new coordinates, the connecting map becomes
		\[
		B
		=
		\Psi A\Psi^{-1}
		=
		\begin{pmatrix}
			8&2&1\\
			0&1&0\\
			0&0&1
		\end{pmatrix}.
		\]
		Thus
		\(B(r,m,n)=(8r+2m+n,m,n),\)
		and iteration gives
		\[
		B^k(r,m,n)
		=
		\left(
		8^kr+(2m+n)\frac{8^k-1}{7},
		m,n
		\right).
		\]
		Since
		\(\frac{8^k-1}{7}\in\mathbb Z\)
		for every $k\geq0$, we can determine the corresponding direct-limit group directly.
		
		Let
		\[
		G_B=\bigcup_{k\geq0}B^{-k}\mathbb Z^3.
		\]
		If $(r,m,n)\in G_B$, then $B^k(r,m,n)\in\mathbb Z^3$ for some $k$. The last two coordinates are unchanged, so
		\(m,n\in\mathbb Z.\)
		The first coordinate then shows that
		\(8^kr\in\mathbb Z,\)
		and hence
		\(r\in\mathbb Z[1/8].\)
		Therefore
		\[
		G_B\subseteq\mathbb Z[1/8]\oplus\mathbb Z\oplus\mathbb Z.
		\]
		
		Conversely, suppose
		\[
		r\in\mathbb Z[1/8],
		\qquad
		m,n\in\mathbb Z.
		\]
		Choose $k$ such that $8^kr\in\mathbb Z$. Since $(8^k-1)/7$ is an integer, the formula for $B^k$ gives
		\(B^k(r,m,n)\in\mathbb Z^3.\)
		Hence $(r,m,n)\in G_B$. Thus
		\[
		G_B=\mathbb Z[1/8]\oplus\mathbb Z\oplus\mathbb Z.
		\]
		Because $\Psi$ is unimodular, it identifies $G_A$ with $G_B$, and therefore
		\[
		K_0(\Omega,S)\cong\mathbb Z[1/8]\oplus\mathbb Z\oplus\mathbb Z
		\]
		as an abelian group.
		
		It remains to determine the order. The strictly positive row vector
		\(\rho=(1,2,1)\)
		satisfies
		\(\rho A=8\rho.\)
		If
		\(\Psi(x)=(r,m,n),\)
		then
		\[
		x
		=
		\Psi^{-1}(r,m,n)
		=
		(r,m+2r,n+2r),
		\]
		and hence
		\(\rho x=7r+2m+n.\)
		
		Suppose first that $x\in G_A^+\setminus\{0\}$. By definition of the positive cone in the direct limit, there exists $k\geq0$ such that
		\[
		A^kx\in\mathbb Z_{\geq0}^3\setminus\{0\}.
		\]
		Since every coordinate of $\rho$ is strictly positive,
		\(0<\rho A^kx=8^k\rho x,\)
		so
		\(7r+2m+n>0.\)
		
		Conversely, suppose
		\(7r+2m+n>0.\)
		Write
		\(B^k(r,m,n)=(R_k,m,n).\)
		Then
		\[
		R_k
		=
		8^kr+(2m+n)\frac{8^k-1}{7}
		=
		\frac{8^k(7r+2m+n)-(2m+n)}{7}.
		\]
		Therefore
		\(R_k\longrightarrow+\infty.\)
		Moreover,
		\[
		A^kx
		=
		\Psi^{-1}(R_k,m,n)
		=
		(R_k,m+2R_k,n+2R_k).
		\]
		For all sufficiently large $k$, all three coordinates are nonnegative. Since $x\in G_A$, there is some $k_0$ such that
		\(A^{k_0}x\in\mathbb Z^3,\)
		and consequently $A^kx\in\mathbb Z^3$ for every $k\geq k_0$. Choosing $k$ sufficiently large therefore gives
		\(A^kx\in\mathbb Z_{\geq0}^3,\)
		so $x\in G_A^+$.
		
		We have proved
		\[
		G^+
		=
		\{0\}
		\cup
		\left\{
		(r,m,n)\in
		\mathbb Z[1/8]\oplus\mathbb Z\oplus\mathbb Z
		\;\middle|\;
		7r+2m+n>0
		\right\}.
		\]
		
		Finally, the order unit is represented by
		\(h^{(1)}=(2,4,4)^T,\)
		and
		\(\Psi(2,4,4)=(2,0,0).\)
		This completes the computation of the ordered group with order unit.
	\end{proof}
	
	The description of the positive cone immediately determines the state of the ordered group.
	
	\begin{corollary}
		\label{cor:state}
		Under the identification of Theorem~\ref{thm:dimension-group}, there is a unique normalized positive homomorphism
		\[
		\tau:K_0(\Omega,S)\longrightarrow\mathbb R,
		\]
		and it is given by
		\(\tau(r,m,n)=\frac{7r+2m+n}{14}.\)
		In particular,
		\(\tau(2,0,0)=1.\)
	\end{corollary}
	
	\begin{proof}
		Set
		\(\lambda(r,m,n)=7r+2m+n.\)
		By Theorem~\ref{thm:dimension-group},
		\[
		G^+
		=
		\{0\}\cup\{x:\lambda(x)>0\},
		\qquad
		u=(2,0,0),
		\]
		and
		\(\lambda(u)=14.\)
		Thus
		\(\tau=\frac{\lambda}{14}\)
		is a normalized positive homomorphism.
		
		Now let
		\[
		\eta:K_0(\Omega,S)\longrightarrow\mathbb R
		\]
		be any normalized positive homomorphism. If $x\in\ker\lambda$, then
		\(\lambda(u\pm Nx)=14>0\)
		for every $N\geq1$. Hence
		\(u\pm Nx\in G^+\)
		and positivity gives
		\(1\pm N\eta(x)\geq0\)
		for every $N$. It follows that
		\(\eta(x)=0.\)
		Thus $\eta$ factors through $\lambda$.
		
		Since
		\[
		\lambda\bigl(K_0(\Omega,S)\bigr)=\mathbb Z[1/8]
		\]
		and $\lambda(u)=14$, the normalization $\eta(u)=1$ forces the induced homomorphism on $\mathbb Z[1/8]$ to be multiplication by $1/14$. Therefore
		\(\eta=\tau.\)
	\end{proof}
	
	The mod-$2$ quotient, which will enter the full-group computation in the next section, is also immediate from the direct-limit description.
	
	\begin{corollary}
		\label{cor:mod2}
		The dimension group satisfies
		\[
		K_0(\Omega,S)/2K_0(\Omega,S)\cong(\mathbb Z/2\mathbb Z)^2.
		\]
	\end{corollary}
	
	\begin{proof}
		By Theorem~\ref{thm:dimension-group},
		\[
		K_0(\Omega,S)\cong\mathbb Z[1/8]\oplus\mathbb Z\oplus\mathbb Z.
		\]
		Multiplication by $2$ is surjective on $\mathbb Z[1/8]$, whereas each integer summand contributes one copy of $\mathbb Z/2\mathbb Z$. Hence
		\[
		K_0(\Omega,S)/2K_0(\Omega,S)\cong(\mathbb Z/2\mathbb Z)^2.
		\]
	\end{proof}
	
	\section{From the dimension group to full-group quotients}
	\label{sec:quotients}
	
	The dimension group computed in Section~\ref{sec:dimension-group} also gives the abelian quotients of the topological full group. We use Matui's index and signature homomorphisms together with
	\(K_0(\Omega,S)/2K_0(\Omega,S)\)
	obtained above. We then return to the symbolic coordinates of the subshift and derive explicit generators for the index kernel and the full group.
	
	\subsection{Index, signature, and abelian quotients}
	
	For $g\in\llbracket S\rrbracket$, let
	\(n_g:\Omega\longrightarrow\mathbb Z\)
	be its continuous cocycle, so that
	\(g(x)=S^{n_g(x)}(x).\)
	Matui's index map \cite[Definition~2.7]{Mat06} is a surjective homomorphism
	\[
	I:\llbracket S\rrbracket\longrightarrow\mathbb Z.
	\]
	If $\mu$ is an $S$-invariant Borel probability measure, then
	\(I(g)=\int_\Omega n_g\,d\mu,\)
	and this value is independent of the choice of $\mu$.
	
	Set
	\(\llbracket S\rrbracket_0:=\ker I.\)
	Since
	\(I(S)=1,\)
	the map
	\[
	\mathbb Z\longrightarrow\llbracket S\rrbracket,
	\qquad
	k\longmapsto S^k,
	\]
	is a section of the index map. Consequently,
	\[
	\llbracket S\rrbracket/\llbracket S\rrbracket_0\cong\mathbb Z,
	\]
	and
	\[
	\llbracket S\rrbracket
	\cong
	\llbracket S\rrbracket_0\rtimes\mathbb Z,
	\]
	where $\mathbb Z$ acts on $\llbracket S\rrbracket_0$ by conjugation with powers of $S$.
	
	The second quotient is described by Matui's signature homomorphism.
	
	\begin{proposition}[Matui]
		\label{prop:matui-signature}
		There is a surjective homomorphism
		\[
		\operatorname{sgn}:
		\llbracket S\rrbracket_0
		\longrightarrow
		K_0(\Omega,S)/2K_0(\Omega,S)
		\]
		whose kernel is $\llbracket S\rrbracket'$. Consequently,
		\[
		\llbracket S\rrbracket_0/\llbracket S\rrbracket'
		\cong
		K_0(\Omega,S)/2K_0(\Omega,S).
		\]
		Moreover, $\llbracket S\rrbracket'$ is simple.
	\end{proposition}
	
	\begin{proof}
		This is the specialization to the present Cantor minimal system of
		\cite[Theorems~4.8--4.9]{Mat06}.
	\end{proof}
	
	Combining this result with Corollary~\ref{cor:mod2} gives the complete abelian quotient.
	
	\begin{corollary}
		\label{cor:full-group-quotients}
		The normal chain
		\[
		\llbracket S\rrbracket'
		\triangleleft
		\llbracket S\rrbracket_0
		\triangleleft
		\llbracket S\rrbracket
		\]
		has successive quotients
		\[
		\llbracket S\rrbracket_0/\llbracket S\rrbracket'
		\cong
		(\mathbb Z/2\mathbb Z)^2
		\]
		and
		\[
		\llbracket S\rrbracket/\llbracket S\rrbracket_0
		\cong
		\mathbb Z.
		\]
		Moreover,
		\[
		\llbracket S\rrbracket/\llbracket S\rrbracket'
		\cong
		\mathbb Z\oplus(\mathbb Z/2\mathbb Z)^2.
		\]
	\end{corollary}
	
	\begin{proof}
		Proposition~\ref{prop:matui-signature} and Corollary~\ref{cor:mod2} give
		\[
		\llbracket S\rrbracket_0/\llbracket S\rrbracket'
		\cong
		(\mathbb Z/2\mathbb Z)^2,
		\]
		while the index map gives
		\[
		\llbracket S\rrbracket/\llbracket S\rrbracket_0
		\cong
		\mathbb Z.
		\]
		
		To identify the full abelianization explicitly, for $g\in\llbracket S\rrbracket$ define
		\[
		\operatorname{ab}(g)
		=
		\left(
		\operatorname{sgn}\!\left(gS^{-I(g)}\right),
		I(g)
		\right)
		\in
		K_0(\Omega,S)/2K_0(\Omega,S)\oplus\mathbb Z.
		\]
		Since
		\(I\!\left(gS^{-I(g)}\right)=0,\)
		the first component is well defined.
		
		Write
		\[
		g=aS^{I(g)},
		\qquad
		h=bS^{I(h)},
		\qquad
		a,b\in\llbracket S\rrbracket_0.
		\]
		Then
		\[
		gh
		=
		a\left(S^{I(g)}bS^{-I(g)}\right)S^{I(g)+I(h)}.
		\]
		The signature class is invariant under conjugation by powers of $S$, by the signature construction of Proposition~\ref{prop:matui-signature}. Indeed, $[1_{S^k(U)}]=[1_U]$ in $K_0(\Omega,S)$ for every clopen $U$ and $k\in\mathbb Z$, since $[f]=[f\circ S^{-1}]$. Hence
		\[
		\operatorname{ab}(gh)
		=
		\operatorname{ab}(g)+\operatorname{ab}(h),
		\]
		so $\operatorname{ab}$ is a homomorphism.
		
		It is surjective because both the index and signature maps are surjective. Moreover,
		\[
		\ker(\operatorname{ab})=\llbracket S\rrbracket'.
		\]
		Therefore
		\[
		\llbracket S\rrbracket/\llbracket S\rrbracket'
		\cong
		K_0(\Omega,S)/2K_0(\Omega,S)\oplus\mathbb Z
		\cong
		(\mathbb Z/2\mathbb Z)^2\oplus\mathbb Z.
		\]
	\end{proof}
	
	The two integer summands that survive modulo $2$ therefore give the finite part of the abelianization. The index map gives the infinite cyclic factor.
	
	\subsection{Explicit generators for the index kernel and the full group}
	
	We next give generators for the index kernel. We use the length-$14$ cylinders from Section~\ref{sec:generators} and two generators of the dimension-group quotient modulo $2$.
	
	For
	\[
	w=w_1\cdots w_{14}\in L_{14}(\Omega),
	\]
	put
	\[
	C_w=[w_1\mathbin{\bullet}w_2\cdots w_{14}]
	\]
	and define
	\[
	\mathcal D_{14}
	=
	\left\{
	\delta_{C_w},
	\delta_{S(C_w)}
	\;\middle|\;
	w\in L_{14}(\Omega)
	\right\}.
	\]
	Equivalently,
	\[
	\mathcal D_{14}
	=
	\left\{
	\delta_{[w_1\mathbin{\bullet}w_2\cdots w_{14}]},
	\delta_{[w_1w_2\mathbin{\bullet}w_3\cdots w_{14}]}
	\;\middle|\;
	w_1\cdots w_{14}\in L_{14}(\Omega)
	\right\}.
	\]
	
	\begin{proposition}
		\label{prop:explicit-kernel-generators}
		With the notation above,
		\[
		\llbracket S\rrbracket_0=\langle\mathcal D_{14}\rangle
		\]
		and
		\[
		\llbracket S\rrbracket=\langle S,\mathcal D_{14}\rangle.
		\]
		In particular, both $\llbracket S\rrbracket_0$ and $\llbracket S\rrbracket$ admit explicit finite generating families in the original symbolic coordinates.
	\end{proposition}
	
	\begin{proof}
		Let
		\(H=\langle\mathcal D_{14}\rangle.\)
		Every element of $\mathcal D_{14}$ is an involution. The index map takes values in $\mathbb Z$, so every involution has index zero. Therefore
		\(H\leq\llbracket S\rrbracket_0.\)
		
		For $w\in L_{14}(\Omega)$, Proposition~\ref{prop:omega-separation} gives
		\(C_w,\qquad S(C_w),\qquad S^2(C_w)\)
		pairwise disjoint. Hence Equation~\eqref{eq:sigma-delta} gives
		\[
		\sigma_{C_w}
		=
		\delta_{C_w}\delta_{S(C_w)}
		\in H.
		\]
		By Corollary~\ref{cor:omega-generators}, these local three-cycles generate the commutator subgroup. Thus
		\(\llbracket S\rrbracket'\leq H.\)
		
		We now show that $H$ maps onto the entire signature quotient
		\(K_0(\Omega,S)/2K_0(\Omega,S).\)
		For a clopen set $U$ such that
		\(U\cap S(U)=\varnothing,\)
		Matui's signature construction gives
		\[
		\operatorname{sgn}(\delta_U)=[1_U]\pmod{2};
		\]
		see \cite[Lemma~3.7 and Section~4]{Mat06}.
		
		Consider the two bases
		\[
		V_2^{(1)}
		\qquad\text{and}\qquad
		V_3^{(1)}
		\]
		of the second and third towers of the first Kakutani--Rokhlin partition. Since $n_1=1$ and $\omega_1=a$, the return-cylinder definition gives
		\[
		V_2^{(1)}=[a\mathbin{\bullet}cabaca],\qquad
		V_3^{(1)}=[a\mathbin{\bullet}cadaca].
		\]
		Both cylinders depend only on coordinates $-1,\ldots,5$. Therefore each is a finite disjoint union of the cylinders $C_w=[w_1\mathbin{\bullet}w_2\cdots w_{14}]$, which specify coordinates $-1,\ldots,12$. More precisely, put
		\[
		\mathcal C_2
		=
		\{C_w:w\in L_{14}(\Omega),\ w_1\cdots w_7=acabaca\},
		\]
		\[
		\mathcal C_3
		=
		\{C_w:w\in L_{14}(\Omega),\ w_1\cdots w_7=acadaca\}.
		\]
		Then
		\[
		V_i^{(1)}
		=
		\bigsqcup_{C\in\mathcal C_i}C,
		\qquad
		i=2,3.
		\]
		By Proposition~\ref{prop:KR-partitions},
		\[
		V_i^{(1)}\cap S(V_i^{(1)})=\varnothing.
		\]
		Consequently, for distinct cylinders $C,D\in\mathcal C_i$, the supports
		\[
		C\sqcup S(C)
		\qquad\text{and}\qquad
		D\sqcup S(D)
		\]
		are disjoint. It follows that the corresponding involutions commute and
		\[
		\delta_{V_i^{(1)}}
		=
		\prod_{C\in\mathcal C_i}\delta_C
		\in H.
		\]
		
		At the first stationary level, the classes
		\[
		[1_{V_2^{(1)}}],
		\qquad
		[1_{V_3^{(1)}}]
		\]
		are represented in the direct-limit coordinates by
		\(e_2=(0,1,0), \qquad e_3=(0,0,1).\)
		Under the unimodular coordinate transformation used in Theorem~\ref{thm:dimension-group},
		\[
		\Psi(e_2)=(0,1,0),
		\qquad
		\Psi(e_3)=(0,0,1).
		\]
		Modulo $2$, these two classes form a basis of
		\[
		K_0(\Omega,S)/2K_0(\Omega,S)\cong(\mathbb Z/2\mathbb Z)^2.
		\]
		Therefore
		\[
		\operatorname{sgn}(H)=K_0(\Omega,S)/2K_0(\Omega,S).
		\]
		
		Since
		\[
		\ker(\operatorname{sgn})=\llbracket S\rrbracket'\leq H,
		\]
		and $H$ surjects onto the signature quotient, we obtain
		\(H=\llbracket S\rrbracket_0.\)
		Hence
		\[
		\llbracket S\rrbracket_0=\langle\mathcal D_{14}\rangle.
		\]
		
		Finally, let $g\in\llbracket S\rrbracket$. Then
		\(I\!\left(gS^{-I(g)}\right)=0,\)
		so
		\[
		gS^{-I(g)}
		\in
		\llbracket S\rrbracket_0
		=
		\langle\mathcal D_{14}\rangle.
		\]
		Therefore
		\[
		g\in\langle S,\mathcal D_{14}\rangle,
		\]
		and hence
		\[
		\llbracket S\rrbracket=\langle S,\mathcal D_{14}\rangle.
		\]
	\end{proof}
	
	\section{Return dynamics and an explicit lamplighter subgroup}
	\label{sec:lamplighter}
	
	We finish with a return-time calculation that gives an explicit subgroup of the topological full group. Matui proved that the commutator subgroup of the topological full group of a Cantor minimal system contains the lamplighter group if and only if the system is not an odometer; see \cite[Theorem~2.4]{Mat13}. For the present substitution system, the return dynamics on a single cylinder allow this embedding to be written explicitly.
	
	Recall that the lamplighter group is
	\[
	L=
	\left(
	\bigoplus_{k\in\mathbb Z}\mathbb Z/2\mathbb Z
	\right)
	\rtimes\mathbb Z,
	\]
	where $\mathbb Z$ acts on the direct sum by shifting the coordinates. For background on wreath products and lamplighter groups, see Benli, Grigorchuk and de la Harpe~\cite[Appendix~B]{BenliGrigorchukHarpe2013}.
	
	\subsection{A two-valued return map}
	
	Set
	\[
	U=[\mathbin{\bullet}b],
	\qquad
	O=[\mathbin{\bullet}bacab]\subset U.
	\]
	The induced dynamics on $U$ is particularly simple.
	
	\begin{lemma}
		\label{lem:b-return-times}
		The sets
		\[
		U,\qquad S(U),\qquad S^2(U),\qquad S^3(U)
		\]
		are pairwise disjoint. Moreover, the first return time to $U$ takes only the values $4$ and $8$. More precisely, if
		\[
		\tau_U(x)=\min\{j\geq1:S^j(x)\in U\},
		\qquad x\in U,
		\]
		then
		\[
		\tau_U(x)=
		\begin{cases}
			4, & x\in O,\\
			8, & x\in U\setminus O.
		\end{cases}
		\]
		
		Consequently, the first return map on $U$, extended by the identity on $\Omega\setminus U$, is the element
		\(\psi\in\llbracket S\rrbracket\)
		given by
		\[
		\psi(x)=
		\begin{cases}
			S^4(x), & x\in O,\\
			S^8(x), & x\in U\setminus O,\\
			x, & x\in\Omega\setminus U.
		\end{cases}
		\]
	\end{lemma}
	
	\begin{proof}
		For a positive integer $N$, let $v_2(N)$ denote its $2$-adic valuation. By Proposition~\ref{prop:vorobets-combinatorics}(1) and (3),
		\[
		\xi_N=b
		\quad\Longleftrightarrow\quad
		v_2(N)\equiv2\pmod3.
		\]
		In particular, every occurrence of $b$ is at a position divisible by $4$.
		
		Every integer satisfying
		\(N\equiv4\pmod8\)
		has $v_2(N)=2$ and therefore carries the letter $b$. Hence successive occurrences of $b$ can be at most $8$ positions apart. Between two consecutive integers congruent to $4$ modulo $8$ there is exactly one further position divisible by $4$, namely their midpoint. This midpoint carries $b$ precisely when its $2$-adic valuation is congruent to $2$ modulo $3$. Thus successive occurrences of $b$ in $\xi$ are separated by either $4$ or $8$ positions.
		
		Every finite word in $L(\Omega)$ occurs in $\xi$, so the same restriction holds around every occurrence of $b$ in every point of $\Omega$. In particular, no two occurrences of $b$ can be separated by $1$, $2$, or $3$ positions. Therefore
		\[
		U,\quad S(U),\quad S^2(U),\quad S^3(U)
		\]
		are pairwise disjoint.
		
		Suppose that the next occurrence of $b$ is four positions after the current one. If the current occurrence is at position $N$, then the letters at positions $N+1$ and $N+3$ are $a$, since these positions are odd. Moreover,
		\(v_2(N+2)=1,\)
		so Proposition~\ref{prop:vorobets-combinatorics}(1) and (3) give the letter $c$ at position $N+2$. Hence the corresponding length-$5$ word is
		\(bacab.\)
		Conversely, an occurrence of $bacab$ gives a return to $U$ after four iterates. Thus
		\[
		\tau_U(x)=4
		\quad\Longleftrightarrow\quad
		x\in O.
		\]
		The only possible first return times are $4$ and $8$, so all remaining points of $U$ have return time $8$. This gives the formulas for $\tau_U$ and $\psi$.
	\end{proof}
	
	\subsection{The binary return itinerary}
	
	The two return times give a binary coding of the induced system. The next property is used in the lamplighter construction.
	
	\begin{lemma}
		\label{lem:lamplighter-independence}
		For every nonempty finite subset $F\subset\mathbb Z$, the function
		\[
		\sum_{k\in F}1_O\circ\psi^k:
		U\longrightarrow\mathbb Z/2\mathbb Z
		\]
		is not identically zero.
	\end{lemma}
	
	\begin{proof}
		Consider the coding
		\[
		\pi:U\longrightarrow\{0,1\}^{\mathbb Z},
		\qquad
		\pi(x)_k=1_O(\psi^k(x)).
		\]
		Then
		\(\pi\circ\psi=\sigma\circ\pi,\)
		where $\sigma$ is the shift on $\{0,1\}^{\mathbb Z}$. Thus $\pi(x)_k$ records whether the $k$-th return gap to $U$ has length $4$ rather than $8$.
		
		We first show that $\pi(U)$ is infinite. Let
		\(B=\{N\geq1:\xi_N=b\}.\)
		By Proposition~\ref{prop:vorobets-combinatorics}(1) and (3),
		\(B=\{N\geq1:v_2(N)\equiv2\pmod3\}.\)
		We claim that $B$ is not eventually periodic.
		
		Let $D\geq1$ and write
		\(D=2^td, \qquad d\ \text{odd}.\)
		Choose $r>t$. Then
		\[
		v_2(2^r+D)
		=
		v_2\!\left(2^t(2^{r-t}+d)\right)
		=
		t,
		\]
		since $2^{r-t}+d$ is odd.
		
		If
		\(t\not\equiv2\pmod3,\)
		choose arbitrarily large $r\equiv2\pmod3$. Then
		\(2^r\in B, \qquad 2^r+D\notin B.\)
		If instead
		\(t\equiv2\pmod3,\)
		choose arbitrarily large $r\not\equiv2\pmod3$. Then
		\(2^r\notin B, \qquad 2^r+D\in B.\)
		Hence no $D\geq1$ is an eventual period of $B$.
		
		Let
		\(p_0<p_1<p_2<\cdots\)
		be the successive elements of $B$. By Lemma~\ref{lem:b-return-times},
		\(p_{j+1}-p_j\in\{4,8\}.\)
		This gap sequence is not eventually periodic. Indeed, if it were eventually periodic with period $q$, then for sufficiently large $N$ the integer
		\[
		D=\sum_{j=0}^{q-1}(p_{N+j+1}-p_{N+j})
		\]
		would be an eventual period of $B$, contradicting the preceding argument.
		
		Encode a gap of length $4$ by $1$ and a gap of length $8$ by $0$. For every $M\geq1$, the first $M$ symbols of this one-sided gap coding are realized as the first $M$ symbols of $\pi(x)$ for some $x\in U$, since the corresponding finite block of $\xi$ belongs to the language of $\Omega$.
		
		Suppose that $\pi(U)$ were finite. Since $\pi(U)$ is shift-invariant, every element of $\pi(U)$ would be periodic. By finiteness, one element of $\pi(U)$ would agree with the above gap coding on arbitrarily long initial blocks. It would therefore agree with it on the entire nonnegative half-line, forcing the gap coding to be periodic. This is a contradiction. Hence $\pi(U)$ is infinite.
		
		We now apply the argument of Matui \cite[Proposition~2.3]{Mat13}. Suppose, to the contrary, that for some nonempty finite $F\subset\mathbb Z$,
		\(\sum_{k\in F}1_O\circ\psi^k=0.\)
		Put
		\(\ell=\min F, \qquad m=\max F.\)
		In terms of the coding $\pi$, this gives a nontrivial finite linear relation over $\mathbb Z/2\mathbb Z$ among translates of the coordinate function.
		
		The relation determines the coordinate immediately to one side of the block
		\(\ell,\ell+1,\ldots,m\)
		from the coordinates in that block. Repeated application determines all coordinates in that direction. Applying the same relation from the opposite end determines all coordinates in the other direction. Consequently, every element of $\pi(U)$ is determined by its coordinates from $\ell$ to $m$, and therefore
		\(|\pi(U)|\leq2^{m-\ell+1}.\)
		This contradicts the infinitude of $\pi(U)$. Hence
		\(\sum_{k\in F}1_O\circ\psi^k\)
		is never identically zero.
	\end{proof}
	
	\subsection{The lamplighter embedding}
	
	We can now realize the lamplighter generators directly from the return map.
	
	\begin{proposition}
		\label{prop:explicit-lamplighter}
		Let $\psi$ be the first return map of Lemma~\ref{lem:b-return-times}, extended by the identity on $\Omega\setminus U$, and put
		\[
		r=\psi S\psi S^{-1},
		\qquad
		s=\delta_O.
		\]
		Then
		\[
		\langle r,s\rangle
		\cong
		\left(
		\bigoplus_{k\in\mathbb Z}\mathbb Z/2\mathbb Z
		\right)
		\rtimes\mathbb Z.
		\]
		
		Moreover, define
		\[
		\widehat r=rS^2r^{-1}S^{-2},
		\qquad
		\widehat s=sS^2s^{-1}S^{-2}.
		\]
		Then
		\[
		\langle\widehat r,\widehat s\rangle
		\cong
		\left(
		\bigoplus_{k\in\mathbb Z}\mathbb Z/2\mathbb Z
		\right)
		\rtimes\mathbb Z
		\]
		and
		\[
		\langle\widehat r,\widehat s\rangle\leq\llbracket S\rrbracket'.
		\]
		Thus the commutator subgroup contains an explicitly described lamplighter subgroup.
	\end{proposition}
	
	\begin{proof}
		The construction follows the mechanism of \cite[Theorem~2.4]{Mat13}; we verify it here for the explicit return system on $U$.
		
		For every clopen set $V\subset U$, the involution $\delta_V$ exchanges $V$ and $S(V)$. Since
		\(U\cap S(U)=\varnothing,\)
		the family of such involutions is naturally identified with addition of characteristic functions modulo $2$. In particular, if
		\(V_1,\ldots,V_n\subset U\)
		are clopen, then
		\[
		\delta_{V_1}\delta_{V_2}\cdots\delta_{V_n}
		=
		\operatorname{id}
		\]
		if and only if
		\(1_{V_1}+1_{V_2}+\cdots+1_{V_n}=0\)
		as a $\mathbb Z/2\mathbb Z$-valued function on $U$.
		
		Since $\psi$ is supported on $U$, the element
		\(r=\psi S\psi S^{-1}\)
		is supported on
		\(U\cup S(U).\)
		For every clopen $V\subset U$,
		\(r\delta_Vr^{-1}=\delta_{\psi(V)}.\)
		Therefore, for every $k\in\mathbb Z$,
		\(r^ksr^{-k}=\delta_{\psi^k(O)}.\)
		
		These conjugates are commuting involutions. If $F\subset\mathbb Z$ is nonempty and finite, then
		\[
		\prod_{k\in F}r^ksr^{-k}=\operatorname{id}
		\]
		would be equivalent to
		\(\sum_{k\in F}1_{\psi^k(O)}=0\)
		on $U$. Since
		\(1_{\psi^k(O)}=1_O\circ\psi^{-k},\)
		this contradicts Lemma~\ref{lem:lamplighter-independence}. Hence no nonempty finite product of distinct conjugates is trivial.
		
		It follows that
		\[
		\left\langle
		r^ksr^{-k}
		\;\middle|\;
		k\in\mathbb Z
		\right\rangle
		\cong
		\bigoplus_{k\in\mathbb Z}\mathbb Z/2\mathbb Z.
		\]
		Conjugation by $r$ shifts these generators:
		\[
		r\left(r^ksr^{-k}\right)r^{-1}
		=
		r^{k+1}sr^{-(k+1)}.
		\]
		Consequently,
		\[
		\langle r,s\rangle
		\cong
		\left(
		\bigoplus_{k\in\mathbb Z}\mathbb Z/2\mathbb Z
		\right)
		\rtimes\mathbb Z.
		\]
		
		It remains to place an explicit copy inside the commutator subgroup. The supports of $r$ and $s$ are contained in
		\(U\cup S(U),\)
		whereas the supports of
		\[
		S^2rS^{-2}
		\qquad\text{and}\qquad
		S^2sS^{-2}
		\]
		are contained in
		\(S^2(U)\cup S^3(U).\)
		By Lemma~\ref{lem:b-return-times}, these two support regions are disjoint. Hence the two corresponding copies of the lamplighter group commute.
		
		Put
		\[
		r_2=S^2rS^{-2},
		\qquad
		s_2=S^2sS^{-2}.
		\]
		Then
		\[
		\widehat r=rr_2^{-1},
		\qquad
		\widehat s=ss_2^{-1}.
		\]
		Identifying
		\(\langle r_2,s_2\rangle\)
		with a second copy of the lamplighter group, the elements $\widehat r$ and $\widehat s$ correspond to
		\[
		(r,r^{-1})
		\qquad\text{and}\qquad
		(s,s^{-1}).
		\]
		Since $s^2=1$, the assignment
		\[
		r\longmapsto r^{-1},
		\qquad
		s\longmapsto s
		\]
		defines an automorphism of the lamplighter group: it sends the lamp $r^ksr^{-k}$ at position $k$ to $r^{-k}sr^k$, the lamp at $-k$. This preserves the commuting involution relations among lamps and the shift action; applying it twice gives the identity. Thus
		\(\langle\widehat r,\widehat s\rangle\)
		is the graph of an automorphism of the lamplighter group inside the product of the two commuting copies. It is therefore itself isomorphic to the lamplighter group.
		
		Finally,
		\[
		\widehat r
		=
		rS^2r^{-1}S^{-2}
		=
		[r,S^2]
		\]
		and
		\[
		\widehat s
		=
		sS^2s^{-1}S^{-2}
		=
		[s,S^2]
		\]
		are commutators. Hence
		\[
		\widehat r,\widehat s\in\llbracket S\rrbracket',
		\]
		and therefore
		\[
		\langle\widehat r,\widehat s\rangle\leq\llbracket S\rrbracket'.
		\]
	\end{proof}
	
	Since the lamplighter group has exponential growth, this explicit embedding also recovers the exponential growth of $\llbracket S\rrbracket'$ in the present system.
	
	\section*{Acknowledgements}
	
	The author thanks his doctoral advisor, Mustafa G\"okhan Benli, for his guidance and support.
	
	\section*{Declarations}
	
	\noindent\textbf{Funding.} No funding was received for conducting this study.
	
	\noindent\textbf{Author contributions.} The author is responsible for the mathematical analysis, computations, and writing and revision of the manuscript.
	
	\noindent\textbf{Competing interests.} The author declares no competing interests.
	
	\noindent\textbf{Data availability.} Data sharing is not applicable to this article as no datasets were generated or analysed during the study.
	
	\noindent\textbf{Declaration of generative AI and AI-assisted technologies.} The author used ChatGPT (OpenAI; GPT-6 during the final editing stage) for English-language editing and LaTeX formatting, including reference styling and layout. The mathematical results and proofs, including the return-word calculations, are the author's own work. The author reviewed and takes full responsibility for the manuscript.

\end{document}